\documentclass[11pt,reqno]{amsart}
\usepackage[T1]{fontenc}
\usepackage{lmodern}
\usepackage{amsmath,amssymb,mathtools}
\usepackage[a4paper,hmargin=28mm,vmargin=25mm]{geometry}
\usepackage[hidelinks]{hyperref}
\hypersetup{pdftitle={Weak majorization and sharp commutator inequalities for powers of positive operators}}
\usepackage{microtype}
\usepackage{orcidlink}
\allowdisplaybreaks[2]
\numberwithin{equation}{section}
\newtheorem{theorem}{Theorem}[section]
\newtheorem{lemma}[theorem]{Lemma}
\newtheorem{corollary}[theorem]{Corollary}
\newtheorem{conjecture}[theorem]{Conjecture}
\newtheorem{proposition}[theorem]{Proposition}
\theoremstyle{remark}

\DeclareMathAlphabet\EuScript{U}{eus}{m}{n}
\DeclareMathAlphabet\EuScriptBold{U}{eus}{b}{n}
\DeclareMathAlphabet\Eurm{U}{eur}{m}{n}
\DeclareMathAlphabet\Eurb{U}{eur}{b}{n}
\newcommand{\mathcalb}{\EuScriptBold}
\providecommand{\iii}{\infty}
\providecommand{\CMcal}{\mathcal}
\makeatletter
\newcommand{\dod}{\negj\mathrel{\rlap{\raisebox{0.3ex} {$\m@th\cdot$}} \raisebox{-0.3ex} {$\m@th\cdot$}}=\negj}
\newcommand{\eqd}{\negj\stackrel{\textnormal{\tiny def}}{=}\negj}
\makeatother
\newcommand{\cci}{ {\mathcalb C}_\iii({\CMcal H}) }
\newcommand{\ccp}{ {\mathcalb C}_{p\negj}\negj({\mathcal H}) }
\newcommand{\BH}{ {\mathcalb B}({\mathcal H})}
\newcommand{\HH}{\mathcal H}
\newcommand{\CP}{{\mathcalb C}_\Phi(\HH)}
\newcommand{\norm}[1]{\left\lVert#1\right\rVert}
\newcommand{\abs}[1]{\left|#1\right|}
\newcommand{\KF}[2]{\left\lVert#1\right\rVert_{(#2)}}

\newcommand{\dd}{\,\mathrm d}
\newcommand{\spn}{\operatorname{span}}
\newcommand{\rank}{\operatorname{rank}}
\newcommand\negj{\;\!\!}               
\newcommand\negd{\:\!\!}

\newcommand\negt{\!}
\newcommand\negc{\;\!\!\!}
\newcommand\negp{\:\!\!\!}

\newcommand\negs{\;\!\!\!\!}

 \newcommand\nnoj[1]{\zzaj{\negd\zzaj{#1}\negd}}                 

 \newcommand\zzaj[1]{\bigl\vert{#1}\bigr\vert}

\title[Weak majorization and sharp commutator inequalities]{Weak majorization and sharp commutator inequalities for powers of positive operators}

\author[M. Lazarevi\'c]{Milan Lazarevi\'c\, \orcidlink{0000-0003-1408-5626}}

\address{University of Belgrade, Faculty of Mathematics,
Studentski trg 16, 11000 Belgrade, Serbia}

\email{milan.lazarevic@matf.bg.ac.rs}

\hypersetup{pdfauthor={Milan Lazarević}}

\date{}
\subjclass[2020]{Primary 47A63, 47A30; Secondary 47B10, 15A60}
\keywords{Generalized commutators, weak majorization, fractional powers, operator-monotone functions, unitarily invariant norms, symmetrically normed ideals}
\begin{document}
\begin{abstract}
Let $A,B,X$ be bounded operators on a separable complex Hilbert space, with $A,B\geqslant aI$ for some $a\geqslant0$ and $X\ne0$. For $0<r<1$ we prove that
\[
 \abs{A^rX-XB^r}\prec_w \norm{X}\negt\left(\negs\left(aI+\frac{\abs{AX-XB}}{\norm{X}}\right)^{\negc r}-a^rI\right),
\]
where $\prec_w$ denotes weak majorization of the corresponding sequences of approximation numbers.

For $a=0$, this majorization proves the conjecture of Bhatia and Kittaneh [\emph{SIAM J. Matrix Anal. Appl.} \textbf{18} (1997), 258--263] for fractional powers and all unitarily invariant norms induced by symmetric norming functions on ideals of compact operators. For powers $p>1$, we establish the reverse weak majorization
\[
 \norm{X}\negt\left(\negs\left(aI+\frac{\abs{AX-XB}}{\norm{X}}\right)^{\negc p}-a^pI\right)
 \prec_w\abs{A^pX-XB^p}.
\]
The constant $1$ in both inequalities is optimal for every fixed $a\geqslant0$ and every admissible exponent.
\end{abstract}
\maketitle

\section{Introduction}

Let $\HH$ be a separable complex Hilbert space and $\BH$ the algebra of bounded operators on $\HH$, with operator norm $\norm{\cdot}$. For positive operators $A,B\in\BH$ and arbitrary $X\in\BH$, our main result is the weak majorization
\[
 \abs{A^rX-XB^r}\prec_w\norm{X}^{1-r}\abs{AX-XB}^r,\qquad 0<r<1.
\]
Here and throughout, weak majorization is understood in terms of approximation numbers. We obtain a sharper estimate when $A$ and $B$ have a common strictly positive lower bound.

When $X=I$, the problem reduces to estimating $A^r-B^r$ in terms of $A-B$, a question studied by Birman, Koplienko and Solomyak \cite{BKS}. For positive $A,B$ and any continuous nonnegative operator-monotone function $f$ on $[0,\infty)$, Ando \cite{Ando} proved that
\begin{equation}\label{eq:ando}
 \norm{f(A)-f(B)}_\Phi\leqslant \norm{f(\abs{A-B})}_\Phi.
\end{equation}
Here $\Phi$ is a symmetric norming function and $\norm{\cdot}_\Phi$ the corresponding unitarily invariant norm on $\CP$. Throughout, inequalities between $\Phi$-norms include the implication that the operator on the left belongs to $\CP$ whenever the one on the right does. For the Schatten--von Neumann classes we use the notation $\mathcalb C_p(\HH)$ and $\norm{\cdot}_p$, $1\leqslant p<\infty$.

For example, taking $f(t)\dod\sqrt t$ and the Hilbert--Schmidt norm in \eqref{eq:ando} recovers the Powers--St{\o}rmer inequality \cite[Lemma~4.1]{PS}
\[
 \nnoj{A^{1/2}-B^{1/2}}_2^2
 \leqslant \nnoj{\abs{A-B}^{1/2}}_2^2
 =\norm{A-B}_1
\]
whenever $A-B$ belongs to the trace class $\mathcalb C_1(\HH)$.

If $X$ is unitary, then $AX-XB=(A-XBX^*)X$. Hence \eqref{eq:ando} applied to $A$ and $XBX^*$ gives, by unitary invariance,
\[
 \norm{f(A)X-Xf(B)}_\Phi\leqslant\norm{f(\abs{AX-XB})}_\Phi.
\]
For arbitrary contractions $X$, Bhatia and Kittaneh \cite[Theorem~2 and Remark~1]{BK} proved that
\begin{equation}\label{eq:bk}
 \norm{f(A)X-Xf(B)}_\Phi
 \leqslant \tfrac54\norm{f(\abs{AX-XB})}_\Phi.
\end{equation}
In the same paper \cite[pp.~258--259]{BK}, they asked whether the factor $5/4$ in \eqref{eq:bk} could be replaced by $1$. For $2\times2$ matrices with $A=B$, they obtained the constant $1$ \cite[Remark~4]{BK}. See also Herrera \cite[Conjecture~1.8]{Herrera}.

In the more general setting of semifinite von Neumann algebras, Bikchentaev, McDonald and Sukochev \cite[Corollary~5.7]{BMS} obtained a uniform submajorization analogue of \cite[Theorem~1]{BK} for a class of rational operator-monotone functions. Although uniform submajorization implies weak majorization, their estimate involves additional factors depending on $X$, and the class of functions considered there does not include $t^r$, $0<r<1$.

For these powers, normalizing $X\ne0$ by its operator norm shows that the Bhatia--Kittaneh conjecture is equivalent to the homogeneous inequality
\begin{equation}\label{eq:target}
 \norm{A^rX-XB^r}_\Phi
 \leqslant \norm{X}^{1-r}\norm{\abs{AX-XB}^r}_\Phi,
 \qquad 0<r<1.
\end{equation}

For the operator norm, the estimate with factor $5/4$ for fractional powers is also recorded in Bhatia \cite[Problem~X.5.3]{Bhatia}. For earlier commutator estimates see Boyadzhiev \cite{Boy} and, for square roots, Loring and Vides \cite{LV}. For fractional powers, Pedersen \cite{Ped} obtained an operator-norm estimate with the constant
\[
 C_r \dod \frac{2^r}{(1-r)^{(1-r)/2}(1+r)^{(1+r)/2}}.
\]
In particular, $C_{1/2}=2^{3/2}3^{-3/4}=1.240806\ldots$. The same constant was subsequently obtained by Joci\'c, Lazarevi\'c and Milo\v{s}evi\'c \cite[Theorem~3.4, (64)]{JLM} for unitarily invariant norms. More precisely, if $\abs{AX-XB}^r\in\CP$, then
\[
 \norm{A^rX-XB^r}_\Phi\leqslant C_r\norm{X}^{1-r}\norm{\abs{AX-XB}^r}_\Phi.
\]

For $f(t)=t^r$, $0<r<1$, the two conjectures formulated by Herrera \cite[Conjectures~1.8 and~1.9]{Herrera} involve the respective upper bounds
\[
 \norm{X}^{1-r}\norm{\abs{AX-XB}^r}_\Phi
 \qquad\text{and}\qquad
 \norm{X}_\Phi^{1-r}\norm{AX-XB}_\Phi^r.
\]
These bounds can differ substantially. For example, for the trace norm take $B\dod0$ and let $A$ and $X$ be orthogonal projections of ranks $1$ and $n$, respectively, with $A\leqslant X$. Then $AX=A$, so the first expression equals $1$ and the second equals $n^{1-r}$. Estimates of the second type in the Hilbert--Schmidt norm are treated in \cite[Proposition~6]{BK} and \cite[Theorem~3.3]{J99}.

In the operator norm, where the two bounds coincide, Colbrook \cite[Theorem~1.1 and Corollary~1.4]{Colbrook} proved \eqref{eq:target} with the optimal constant $1$ and obtained a sharper estimate when $A$ and $B$ have a common positive lower bound. He also treated continuous nonnegative operator-monotone functions \cite[Theorem~1.5]{Colbrook}.

We consider the first of Herrera's two bounds, namely the one in \eqref{eq:target}. By homogeneity we may assume that $\norm X=1$. Writing $s_j(T)$ for the $j$th approximation number of $T\in\BH$, we see from the Ky Fan dominance principle \cite[Proposition~2.4]{Hiai} that \eqref{eq:target} holds for every $\Phi$ if
\[
 \sum_{j=1}^m s_j(A^rX-XB^r)
 \leqslant\sum_{j=1}^m s_j(AX-XB)^r,
 \qquad m\geqslant1.
\]
Since $s_1(T)=\norm T$, the case $m=1$ is precisely Colbrook's operator-norm estimate. For $m>1$, bounding each term on the left by $\norm{A^rX-XB^r}$ gives only $ms_1(AX-XB)^r$. If, for instance, $AX-XB$ has rank one, the resulting bound exceeds the right-hand side of the desired inequality by a factor of $m$.

We prove the partial sum inequality for every $m$ and retain Colbrook's refinement when $A,B\geqslant aI$ for some $a>0$. To see how the lower bound enters the estimate, put $f_a(x)\eqd(a+x)^r-a^r$ for $x\geqslant0$. Then
\begin{align*}
 AX-XB&=(A-aI)X-X(B-aI),\\
 A^rX-XB^r&=f_a(A-aI)X-Xf_a(B-aI).
\end{align*}
Thus the shift by $aI$ leaves $AX-XB$ unchanged and replaces the power function by $f_a$. For $a>0$, subadditivity and concavity of $x^r$ give, respectively,
\[
 f_a(x)\leqslant x^r,\qquad f_a(x)\leqslant ra^{r-1}x,\qquad x\geqslant0.
\]
The latter estimate, together with Theorem~\ref{thm:main} below, yields
\[
 \norm{A^rX-XB^r}_p\leqslant ra^{r-1}\norm{AX-XB}_p,\qquad 1\leqslant p<\infty,
\]
whenever $a>0$ and $AX-XB\in\mathcalb C_p(\HH)$, with the coefficient obtained by Kittaneh and Kosaki \cite{KK} for equal positive lower bounds.

For $\norm X=1$, the refinement consists in replacing $s_j(AX-XB)^r$ by $f_a(s_j(AX-XB))$ in the sum on the right. We state the result for arbitrary $X\ne0$.

\begin{theorem}\label{thm:main}
Let $\HH$ be a separable complex Hilbert space, let $A,B,X\in\BH$, and suppose $A,B\geqslant aI$ for some $a\geqslant0$. If $X\ne0$ and $0<r<1$, then
\begin{equation}\label{eq:main}
 \abs{A^rX-XB^r}\prec_w
 \norm{X}\negt\left(\negp\left(aI+\frac{\abs{AX-XB}}{\norm{X}}\right)^{\negt r}-a^rI\right).
\end{equation}
In particular,
\begin{equation}\label{eq:unshift}
 \abs{A^rX-XB^r}\prec_w \norm{X}^{1-r}\abs{AX-XB}^r.
\end{equation}
If the right-hand side of \eqref{eq:main} belongs to $\CP$, then $A^rX-XB^r\in\CP$ and
\begin{equation}\label{eq:mainnorm}
 \norm{A^rX-XB^r}_\Phi
 \leqslant \norm{X}\norm{\left(aI+\frac{\abs{AX-XB}}{\norm{X}}\right)^{\negt r}-a^rI}_\Phi.
\end{equation}
In particular, if $\abs{AX-XB}^r\in\CP$, then \eqref{eq:target} holds. The constant $1$ is optimal for each $a\geqslant0$ and each $r\in(0,1)$.
\end{theorem}

No compactness assumption on either generalized commutator is required in \eqref{eq:main}. The inequalities \eqref{eq:target} and \eqref{eq:unshift} hold trivially for $X=0$.

Our second main result, Theorem~\ref{thm:powers}, concerns powers greater than one. For every $p>1$ it gives
\[
 \abs{AX-XB}^p\prec_w\norm X^{p-1}\abs{A^pX-XB^p}.
\]
In particular, if $A^pX-XB^p$ is of trace class, then $AX-XB$ belongs to the Schatten--von Neumann class $\ccp$ and
\[
 \norm{AX-XB}_p^p\leqslant\norm X^{p-1}\norm{A^pX-XB^p}_1.
\]
A refinement for $A,B\geqslant aI$, $a>0$, is also given in Theorem~\ref{thm:powers}.
We briefly describe the proof of Theorem~\ref{thm:main}, from which Theorem~\ref{thm:powers} will follow by convexity.

The essential part of the proof is finite-dimensional. Let $M,K\in\mathbb C^{n\times n}$ with $M\geqslant0$ and $K^*=-K$. Put $H \dod MK-KM$. For $\norm K=1$, Colbrook \cite[Lemma~1.2]{Colbrook} proved that every unit eigenvector $e$ of $H$ corresponding to an eigenvalue $\lambda$ with $\abs{\lambda}=\norm H$ satisfies
\[
 2e^*Me\geqslant\norm{H}.
\]
To estimate sums of singular values, we need a corresponding inequality involving several eigenvectors of $H$. Lemma~\ref{lem:orbital} extends this estimate to skew-adjoint contractions $K$ and weights $b_1\geqslant\cdots\geqslant b_m\geqslant0$, where $1\leqslant m\leqslant n$. More precisely, if $e_1,\ldots,e_m$ are orthonormal eigenvectors of $H$ with $He_i=\lambda_i e_i$ and $|\lambda_i|=s_i(H)$, then
\[
 \sum_{i=1}^m b_i s_i(H)\leqslant 2\sum_{i=1}^m b_i e_i^*Me_i.
\]

For $t\geqslant0$, put $M_t \eqd M(I+tM)^{-1}$. For each integer $m\geqslant1$, denote the Ky Fan $m$-norm by $\KF{\cdot}{m}$. Applying Lemma~\ref{lem:orbital} to $M_t$ and $K$ with $\norm K\leqslant1$ yields the integral estimate of Lemma~\ref{lem:integrated},
\[
 \int_0^\tau\KF{M_tK-KM_t}{m}\dd t
 \leqslant\sum_{j=1}^m\log(1+\tau s_j(MK-KM)),\qquad \tau>0.
\]
Since $\int_0^\tau M_t\dd t=\log(I+\tau M)$, the triangle inequality gives the weak majorization for logarithms in Corollary~\ref{cor:log}. An integral representation of $x^r$ then yields the fractional-power inequality for matrices. The extension to bounded operators is established in Lemma~\ref{lem:infinite}, and a block matrix argument completes the proof of Theorem~\ref{thm:main}. In Section~\ref{sec:scope} we consider the corresponding problem for arbitrary continuous nonnegative operator-monotone functions.

\section{Notation and preliminaries}\label{sec:prelim}

Let $\cci$ denote the ideal of compact operators in $\BH$. For $T\in\BH$, let $\abs T \eqd (T^*T)^{1/2}$ and let
\begin{equation}\label{eq:approx}
 s_j(T) \eqd \inf\{\norm{T-F}: F\in\BH,\ \rank F<j\},\qquad j\geqslant1,
\end{equation}
denote the $j$th approximation number of $T$. These numbers coincide with the generalized singular values of $T$.

We recall the following properties of approximation numbers from Hiai \cite[Proposition~1.4]{Hiai}. In particular, if $E_{\abs{T}}$ is the spectral measure of $\abs{T}$, then
\begin{equation}\label{eq:spectralcount}
 s_j(T)=\inf\{c\geqslant0:\dim E_{\abs{T}}((c,\infty))\HH<j\}.
\end{equation}
For compact $T$ these are the usual singular values, in nonincreasing order and counted with multiplicities. In finite dimension we extend the sequence by zeros. It follows from \eqref{eq:approx} that
\[
 T\in\cci\quad\Longleftrightarrow\quad
 \lim_{j\to\infty}s_j(T)=0.
\]
For $T,U,V\in\BH$, $\alpha\in\mathbb C$ and $j\geqslant1$, we have
\begin{equation}\label{eq:basicproperties}
 \begin{gathered}
 s_1(T)=\norm{T},\qquad s_j(T)=s_j(T^*)=s_j(\abs{T}),\\
 s_j(\alpha T)=\abs{\alpha}s_j(T),\qquad
 s_j(UTV)\leqslant\norm{U}\norm{V}s_j(T).
 \end{gathered}
\end{equation}
In particular, if $P$ is an orthogonal projection on $\HH$, then $s_j(PTP)\leqslant s_j(T)$. For $S,T\in\BH$ and $j\geqslant1$, \eqref{eq:approx} also gives
\begin{equation}\label{eq:lipschitz}
 \abs{s_j(S)-s_j(T)}\leqslant\norm{S-T}.
\end{equation}
Furthermore, by \cite[Proposition~1.4(11)]{Hiai}, for every positive $T\in\BH$ and every continuous nondecreasing function $g:[0,\infty)\to[0,\infty)$ satisfying $g(0)=0$,
\begin{equation}\label{eq:fcapprox}
 s_j(g(T))=g(s_j(T)),\qquad j\geqslant1.
\end{equation}
In dimension $n$, the condition $g(0)=0$ ensures that both sides vanish for $j>n$. For the spectral theorem and the Borel and continuous functional calculi, see \cite[Ch.~VII]{ReedSimon}.

The proof of Lemma~\ref{lem:infinite} will require the following continuity and lower semicontinuity properties of the Ky Fan norms. For $T\in\BH$ and $m\geqslant1$, the Ky Fan $m$-norm is given by
\[
 \KF{T}{m} \eqd \sum_{j=1}^m s_j(T).
\]
For the classical case of compact operators see Fan \cite{Fan}. The triangle inequality follows from \cite[Theorem~1.17]{Hiai}. For $S,T\in\BH$, it follows that
\[
 \abs{\KF{S}{m}-\KF{T}{m}}\leqslant\KF{S-T}{m}\leqslant m\norm{S-T}.
\]
Thus each Ky Fan norm is continuous with respect to the operator norm. For weak operator convergence we shall use lower semicontinuity \cite[Proposition~2.11]{Hiai}. If $T_n\to T$ in the weak operator topology, then
\begin{equation}\label{eq:lsc}
 \KF{T}{m}\leqslant\liminf_{n\to\infty}\KF{T_n}{m}.
\end{equation}
For $S,T\in\BH$, we write
\[
 S\prec_w T\quad\Longleftrightarrow\quad
 \KF{S}{m}\leqslant\KF{T}{m}\quad\text{for all }m\geqslant1.
\]

We recall the connection between weak majorization and symmetrically normed ideals, following Gohberg and Kre\u{\i}n \cite{GK}, Hiai \cite{Hiai} and Simon \cite{Simon}.
Let $\Phi$ be a symmetric norming function on finitely supported sequences. For $T\in\cci$, put
\[
 \norm{T}_\Phi \eqd \sup_{m\geqslant1}\Phi(s_1(T),\ldots,s_m(T),0,\ldots).
\]
For the corresponding symmetrically normed ideal we use the convention (cf.~Hiai \cite[Theorem~2.5]{Hiai})
\[
 \CP \eqd \{T\in\cci:\norm{T}_\Phi<\infty\}.
\]
Throughout the paper, $\CP$ consists of compact operators, even when the extended symmetric norm associated with $\Phi$ is finite on $\BH$. By the Ky Fan dominance principle \cite[Proposition~2.4]{Hiai}, $\CP$ is a fully symmetric ideal (see \cite{BMS}). Explicitly, for $S,T\in\BH$,
\[
 S\prec_w T,\quad T\in\CP
 \quad\Longrightarrow\quad S\in\CP\quad\text{and}\quad\norm{S}_\Phi\leqslant\norm{T}_\Phi.
\]

\section{Ky Fan norms and weak majorization for logarithms}\label{sec:resolvent}

We first extend Colbrook's estimate \cite[Lemma~1.2]{Colbrook} by considering a weighted sum over $m$ orthonormal eigenvectors of $MK-KM$ whose eigenvalues have the largest absolute values, counted with multiplicities.

\begin{lemma}\label{lem:orbital}
Let $M,K\in\mathbb C^{n\times n}$ satisfy $M\geqslant0$, $K^*=-K$ and $\norm K\leqslant1$. Put $H \dod MK-KM=H^*$. Let $\{e_i\}_{i=1}^n$ be an orthonormal basis of $\mathbb C^n$ such that
\[
 He_i=\lambda_i e_i,\qquad \abs{\lambda_i}=s_i(H),\qquad i=1,\ldots,n.
\]
Then, for every $1\leqslant m\leqslant n$ and all $b_1\geqslant\cdots\geqslant b_m\geqslant0$,
\begin{equation}\label{eq:orbital}
 \sum_{i=1}^m b_i\bigl(2e_i^*Me_i-s_i(H)\bigr)\geqslant0.
\end{equation}
\end{lemma}

\begin{proof}
Put $h_i \dod |\lambda_i|$ and $\mu_i \dod e_i^*Me_i$, $i=1,\ldots,n$. We first estimate $\mu_i-h_i/2$ separately for positive and negative eigenvalues of $H$. We then combine these estimates using the monotonicity of $(b_i)$ and $(h_i)$.

For $t\in\mathbb R$ let $U_t \eqd e^{tK}$ and $u_{ij}(t)\eqd e_i^*U_te_j$. Since $K^*=-K$, the matrix $U_t$ is unitary and
\[
 \frac{\dd}{\dd t}(U_tMU_t^*)=-U_tHU_t^*,\qquad
 \frac{\dd}{\dd t}(U_t^*MU_t)=U_t^*HU_t.
\]
Integration over $[0,\pi/4]$, together with the positivity of $M$, yields
\begin{equation}\label{eq:twointegrals}
\begin{aligned}
 \int_0^{\pi/4} U_tHU_t^*\dd t
 &=M-U_{\pi/4}MU_{\pi/4}^*\leqslant M,\\
 -\int_0^{\pi/4} U_t^*HU_t\dd t
 &=M-U_{\pi/4}^*MU_{\pi/4}\leqslant M.
\end{aligned}
\end{equation}
To estimate the diagonal entries of the integrands in \eqref{eq:twointegrals}, we first derive a lower bound for $|u_{ii}(t)|$. Put $L\dod-iK$. Since $L=L^*$ and $\sigma(L)\subseteq[-1,1]$, the spectral theorem implies that, for $0\leqslant t\leqslant\pi/4$,
\[
 \frac{U_t+U_t^*}{2}=\cos(tL)\geqslant(\cos t)I.
\]
Consequently, $|u_{ii}(t)|\geqslant\operatorname{Re}u_{ii}(t)\geqslant\cos t$ and hence
\[
 2|u_{ii}(t)|^2-1\geqslant\cos(2t).
\]

Suppose that $\lambda_i>0$. Using $H=\sum_{j=1}^n\lambda_j e_je_j^*$ and $\sum_{j=1}^n|u_{ij}(t)|^2=1$, we have
\begin{align*}
 e_i^*U_tHU_t^*e_i
 &=\sum_{j=1}^n\lambda_j|u_{ij}(t)|^2\\
 &=-h_i+\sum_{j=1}^n(h_i+\lambda_j)|u_{ij}(t)|^2\\
 &=h_i\bigl(2|u_{ii}(t)|^2-1\bigr)
   +\sum_{j\ne i}(h_i+\lambda_j)|u_{ij}(t)|^2\\
 &\geqslant h_i\cos(2t)
   +\sum_{\lambda_j<0}(h_i-h_j)|u_{ij}(t)|^2,
\end{align*}
since $h_i+\lambda_j\geqslant0$ whenever $\lambda_j\geqslant0$. Integrating and using the first inequality in \eqref{eq:twointegrals} together with $\int_0^{\pi/4}\cos(2t)\dd t=1/2$, we obtain
\begin{equation}\label{eq:positive-eigenvalue}
 \mu_i-\frac{h_i}{2}\geqslant
 \sum_{\lambda_j<0}(h_i-h_j)\int_0^{\pi/4}|u_{ij}(t)|^2\dd t.
\end{equation}

Similarly, if $\lambda_j<0$, then $\lambda_j=-h_j$ and $\sum_{i=1}^n|u_{ij}(t)|^2=1$, whence
\begin{align*}
 -e_j^*U_t^*HU_te_j
 &=-\sum_{i=1}^n\lambda_i|u_{ij}(t)|^2\\
 &=h_j\bigl(2|u_{jj}(t)|^2-1\bigr)
   +\sum_{i\ne j}(h_j-\lambda_i)|u_{ij}(t)|^2\\
 &\geqslant h_j\cos(2t)
   +\sum_{\lambda_i>0}(h_j-h_i)|u_{ij}(t)|^2.
\end{align*}
The second inequality in \eqref{eq:twointegrals} now gives
\begin{equation}\label{eq:negative-eigenvalue}
 \mu_j-\frac{h_j}{2}\geqslant
 \sum_{\lambda_i>0}(h_j-h_i)\int_0^{\pi/4}|u_{ij}(t)|^2\dd t.
\end{equation}

To complete the proof, set $b_i\dod0$ for $m<i\leqslant n$. Observe that $\mu_i-h_i/2=\mu_i\geqslant0$ if $\lambda_i=0$. Multiplying \eqref{eq:positive-eigenvalue} and \eqref{eq:negative-eigenvalue} by $b_i$ and $b_j$, respectively, and summing over all $i$ with $\lambda_i>0$ and all $j$ with $\lambda_j<0$, we obtain
\begin{align*}
 \sum_{i=1}^m b_i\left(\mu_i-\frac{h_i}{2}\right)
 &\geqslant\sum_{\lambda_i>0>\lambda_j}
 \bigl(b_i(h_i-h_j)+b_j(h_j-h_i)\bigr)
 \int_0^{\pi/4}|u_{ij}(t)|^2\dd t\\
 &=\sum_{\lambda_i>0>\lambda_j}
 (b_i-b_j)(h_i-h_j)\int_0^{\pi/4}|u_{ij}(t)|^2\dd t\\
 &\geqslant0,
\end{align*}
where the last inequality follows from $(b_i-b_j)(h_i-h_j)\geqslant0$ for all $i,j$, since both $(b_i)_{i=1}^n$ and $(h_i)_{i=1}^n$ are nonincreasing. This~proves~\eqref{eq:orbital}.
\end{proof}

To derive a weak majorization inequality for logarithms, we use the identity
\[
 \frac{\dd}{\dd t}\log(I+tM)=M(I+tM)^{-1},\qquad M\geqslant0,\quad t\geqslant0.
\]
The following lemma estimates the integral of the Ky Fan norm of the resulting commutator.

\begin{lemma}\label{lem:integrated}
Let $M,K\in\mathbb C^{n\times n}$ satisfy $M\geqslant0$, $K^*=-K$ and $\norm K\leqslant1$. For $t\geqslant0$ set
\[
 M_t \eqd M(I+tM)^{-1},\qquad H_t \eqd M_tK-KM_t.
\]
For every $\tau>0$ and every $m\geqslant1$,
\begin{equation}\label{eq:integrated}
 \int_0^\tau\KF{H_t}{m}\dd t\leqslant\sum_{i=1}^m\log(1+\tau s_i(H_0)).
\end{equation}
\end{lemma}

\begin{proof}
Fix $\tau>0$. Since $s_i(H_t)=0$ for $i>n$, replacing $m$ by $\min\{m,n\}$ leaves both sides of \eqref{eq:integrated} unchanged. We may therefore assume $m\leqslant n$.

For $c\geqslant0$, the scalar function $h(t) \eqd c/(1+tc)$ satisfies $h'(t)=-h(t)^2$ and
\[
 \int_t^\tau h(u)\dd u
 =\log\frac{1+\tau c}{1+tc}
 =\log(1+(\tau-t)h(t)).
\]
Write $h_i(t)\eqd s_i(H_t)$ for $1\leqslant i\leqslant n$. In view of the preceding identity, we define
\[
 F(t) \eqd \sum_{i=1}^m\log(1+(\tau-t)h_i(t)),\qquad t\in[0,\tau].
\]
Since $F(0)=\sum_{i=1}^m\log(1+\tau s_i(H_0))$ and $F(\tau)=0$, it suffices to prove that $F$ is absolutely continuous and that
\[
 F'(t)\leqslant-\sum_{i=1}^m h_i(t)=-\KF{H_t}{m}
 \quad\text{for almost every }t\in(0,\tau).
\]

Let $M=\sum_{\ell=1}^d x_\ell E_\ell$ be the spectral decomposition of $M$. For $t\in[0,\tau]$ we have
\[
 M_t=\sum_{\ell=1}^d\frac{x_\ell}{1+tx_\ell}E_\ell\geqslant0,\qquad
 M_t'=-\sum_{\ell=1}^d\frac{x_\ell^2}{(1+tx_\ell)^2}E_\ell=-M_t^2.
\]
Consequently,
\begin{equation}\label{eq:evolution}
\begin{aligned}
 H_t'&=-M_t^2K+KM_t^2\\
 &=-M_t(M_tK-KM_t)-(M_tK-KM_t)M_t\\
 &=-M_tH_t-H_tM_t.
\end{aligned}
\end{equation}
By \eqref{eq:lipschitz} and the boundedness of $H_t'$ on $[0,\tau]$, each $h_i$ is Lipschitz continuous on this interval. Consequently, $F$ is Lipschitz continuous and hence absolutely continuous. Since there are only finitely many $h_i$, all of them are differentiable for almost every $t\in(0,\tau)$. Fix such a $t$. Then
\begin{align*}
 F'(t)+\sum_{i=1}^m h_i(t)
 &=\sum_{i=1}^m\left(\frac{-h_i(t)+(\tau-t)h_i'(t)}{1+(\tau-t)h_i(t)}+h_i(t)\negt\right)\\
 &=\sum_{i=1}^m\frac{(\tau-t)\bigl(h_i'(t)+h_i(t)^2\bigr)}{1+(\tau-t)h_i(t)}.
\end{align*}

To determine the sign of this sum, we express the derivatives $h_i'(t)$ in terms of the eigenvectors of $H_t$. Since $H_t=H_t^*$, choose an orthonormal basis $e_1,\ldots,e_n$ of $\mathbb C^n$ such that
\[
 H_te_i=\lambda_i e_i,\qquad |\lambda_i|=h_i(t),\qquad 1\leqslant i\leqslant n.
\]
Put $\mu_i(t) \dod e_i^*M_te_i$. By Lemma~\ref{lem:orbital}, for every $b_1\geqslant\cdots\geqslant b_m\geqslant0$,
\[
 \sum_{i=1}^m b_i\bigl(h_i(t)-2\mu_i(t)\bigr)\leqslant0.
\]
This suggests expressing $h_i'(t)+h_i(t)^2$ in the form
\[
 h_i'(t)+h_i(t)^2=h_i(t)\bigl(h_i(t)-2\mu_i(t)\bigr).
\]
Equivalently, we must show that
\begin{equation}\label{eq:derivative}
 h_i'(t)=-2h_i(t)\mu_i(t),\qquad 1\leqslant i\leqslant m.
\end{equation}

To prove \eqref{eq:derivative}, we first differentiate the partial sums $u\mapsto\KF{H_u}{j}$ at $u=t$. This suffices since, with $\KF{H_u}{0}\eqd0$, we have
\[
 h_j(u)=\KF{H_u}{j}-\KF{H_u}{j-1},\qquad 1\leqslant j\leqslant m.
\]
Set $\sigma_i \dod \operatorname{sgn}(\lambda_i)$, with $\operatorname{sgn}(0)=0$. Keeping $e_i$ and $\sigma_i$ fixed as $u$ varies, we have for $1\leqslant j\leqslant m$ and $u\geqslant0$
\begin{equation}\label{eq:partialbound}
 \sum_{i=1}^j\sigma_i e_i^*H_u e_i
 \leqslant\sum_{i=1}^j e_i^*\abs{H_u}e_i
 \leqslant\sum_{i=1}^j h_i(u).
\end{equation}
The first inequality follows from $-\abs{H_u}\leqslant H_u\leqslant\abs{H_u}$. For the second, let $P_j$ be the orthogonal projection onto $\spn\{e_1,\ldots,e_j\}$. By \eqref{eq:basicproperties},
\begin{align*}
 \sum_{i=1}^j e_i^*\abs{H_u}e_i
 &=\operatorname{tr}(P_j\abs{H_u}P_j)
 =\sum_{i=1}^j s_i(P_j\abs{H_u}P_j)\\
 &\leqslant\sum_{i=1}^j s_i(H_u)=\sum_{i=1}^j h_i(u).
\end{align*}

Both inequalities in \eqref{eq:partialbound} become equalities at $u=t$, since $H_te_i=\lambda_i e_i$ and $\abs{H_t}e_i=|\lambda_i|e_i$ imply that
\[
 \sigma_i e_i^*H_te_i=\sigma_i\lambda_i=|\lambda_i|
 =e_i^*\abs{H_t}e_i=h_i(t).
\]
Thus the function
\[
 u\mapsto\sum_{i=1}^j h_i(u)-\sum_{i=1}^j\sigma_i e_i^*H_u e_i
\]
is nonnegative by \eqref{eq:partialbound} and vanishes at $u=t$. Since $0<t<\tau$ and the function is differentiable at $t$, its derivative there is zero. The vectors $e_i$ and the signs $\sigma_i$ are independent of $u$, whence
\begin{equation}\label{eq:partialderivative}
 \sum_{i=1}^j h_i'(t)=\sum_{i=1}^j\sigma_i e_i^*H_t'e_i,
 \qquad 1\leqslant j\leqslant m.
\end{equation}
Taking successive differences in \eqref{eq:partialderivative} and using \eqref{eq:evolution}, we obtain
\begin{align*}
 h_j'(t)&=\sigma_j e_j^*H_t'e_j\\
 &=-\sigma_j\bigl(e_j^*M_tH_te_j+e_j^*H_tM_te_j\bigr)\\
 &=-2\sigma_j\lambda_j e_j^*M_te_j=-2h_j(t)\mu_j(t).
\end{align*}
This proves \eqref{eq:derivative}. At the chosen point $t$, the argument applies to every orthonormal eigenbasis satisfying $|\lambda_i|=h_i(t)$, even when singular values coincide.

Returning to the expression for $F'(t)+\sum_{i=1}^m h_i(t)$, put
\[
 b_i(t) \eqd \frac{(\tau-t)h_i(t)}{1+(\tau-t)h_i(t)},\qquad 1\leqslant i\leqslant m.
\]
Since $x\mapsto(\tau-t)x/(1+(\tau-t)x)$ is nonnegative and increasing on $[0,\infty)$, we have $b_1(t)\geqslant\cdots\geqslant b_m(t)\geqslant0$. By \eqref{eq:derivative} and Lemma~\ref{lem:orbital} applied to $M_t$ and $K$,
\begin{align*}
 F'(t)+\sum_{i=1}^m h_i(t)
 &=\sum_{i=1}^m\frac{(\tau-t)h_i(t)\bigl(h_i(t)-2\mu_i(t)\bigr)}
                        {1+(\tau-t)h_i(t)}\\
 &=\sum_{i=1}^m b_i(t)\bigl(h_i(t)-2\mu_i(t)\bigr)\leqslant0.
\end{align*}
Integrating over $[0,\tau]$ and using the absolute continuity of $F$, we obtain
\[
 \int_0^\tau\KF{H_t}{m}\dd t\leqslant-\int_0^\tau F'(t)\dd t
 =F(0)-F(\tau)=\sum_{i=1}^m\log(1+\tau h_i(0)),
\]
which proves \eqref{eq:integrated}.
\end{proof}

\begin{corollary}\label{cor:log}
Let $M,K\in\mathbb C^{n\times n}$ satisfy $M\geqslant0$, $K^*=-K$ and $\norm K\leqslant1$. Then for every $\tau>0$,
\begin{equation}\label{eq:log}
 \abs{\log(I+\tau M)K-K\log(I+\tau M)}\prec_w\log(I+\tau\abs{MK-KM}).
\end{equation}
\end{corollary}
\begin{proof}
With the notation of Lemma~\ref{lem:integrated}, the spectral theorem gives
\[
 \int_0^\tau M_t\dd t=\log(I+\tau M).
\]
Hence, by the triangle inequality and \eqref{eq:integrated}, for every $m\geqslant1$,
\begin{align*}
 &\KF{\log(I+\tau M)K-K\log(I+\tau M)}{m}\\*
 &\quad=\KF{\int_0^\tau H_t\dd t}{m}
 \leqslant\int_0^\tau\KF{H_t}{m}\dd t\\*
 &\quad\leqslant\sum_{i=1}^m\log(1+\tau s_i(H_0)).
\end{align*}
This proves \eqref{eq:log}.
\end{proof}

\section{Proof of the main theorem}\label{sec:main}

We first deduce the fractional-power inequality for matrices from Corollary~\ref{cor:log}. The extension to bounded operators is obtained by considering operators with finite spectrum and then approximating arbitrary positive operators in the operator norm. Finally, the assertion of Theorem~\ref{thm:main} follows by a block matrix argument on $\HH\oplus\HH$.

\begin{lemma}\label{lem:finite}
Let $a\geqslant0$ and $0<r<1$. If $M,K\in\mathbb C^{n\times n}$ satisfy $M\geqslant aI$, $K^*=-K$ and $\norm K\leqslant1$, then
\begin{equation}\label{eq:selfadj}
 \abs{M^rK-KM^r}\prec_w(aI+\abs{MK-KM})^r-a^rI.
\end{equation}
\end{lemma}
\begin{proof}
Since $0<r<1$, we have
\[
 0<c_r^{-1} \eqd \int_0^\infty\frac{\log(1+u)}{u^{1+r}}\dd u<\infty,
\]
as follows from the estimates
\[
 \log(1+u)\leqslant
 \begin{cases}
 u,&0<u\leqslant1,\\
 \log 2+\log u,&u\geqslant1.
 \end{cases}
\]
For $x>0$, the substitution $u=\tau x$ gives
\begin{equation}\label{eq:powerrep}
 x^r=c_r\int_0^\infty\log(1+\tau x)\frac{\dd \tau}{\tau^{1+r}},
\end{equation}
which also holds for $x=0$.

Applying \eqref{eq:powerrep} to the eigenvalues of $M$ and using the spectral theorem, we obtain
\[
 M^r=c_r\int_0^\infty\log(I+\tau M)\frac{\dd\tau}{\tau^{1+r}},
\]
where the integral converges in operator norm, since
\[
 \int_0^\infty\norm{\log(I+\tau M)}\frac{\dd\tau}{\tau^{1+r}}
 =\int_0^\infty\log(1+\tau\norm M)\frac{\dd\tau}{\tau^{1+r}}
 =\frac{\norm M^r}{c_r}<\infty.
\]
Applying the bounded linear map
\[
 \mathbb C^{n\times n}\ni W\mapsto WK-KW\in\mathbb C^{n\times n}
\]
 to both sides and using the triangle inequality for the Ky Fan norm, we obtain for every $m\geqslant1$
\begin{align*}
 \KF{M^rK-KM^r}{m}
 &=c_r\KF{\int_0^\infty\big(\log(I+\tau M)K-K\log(I+\tau M)\big)
                  \frac{\dd\tau}{\tau^{1+r}}}{m}\\*
 &\leqslant c_r\int_0^\infty\KF{\log(I+\tau M)K-K\log(I+\tau M)}{m}
                  \frac{\dd\tau}{\tau^{1+r}}.
\end{align*}

To estimate the integrand, put $N \dod M-aI\geqslant0$ and $H \dod MK-KM=NK-KN$. Since
\[
 I+\tau M=(1+a\tau)\left(I+\frac{\tau}{1+a\tau}N\right),
\]
the continuous functional calculus gives
\[
 \log(I+\tau M)=\log(1+a\tau)I+\log\left(I+\frac{\tau}{1+a\tau}N\right).
\]
Since $\log(1+a\tau)I$ commutes with $K$, Corollary~\ref{cor:log} applied to $N$ and $K$ with parameter $\tau/(1+a\tau)$ gives
\begin{equation}\label{eq:shiftlog}
\begin{aligned}
 &\KF{\log(I+\tau M)K-K\log(I+\tau M)}{m}\\
 &\qquad\leqslant\sum_{i=1}^m\log\left(1+\frac{\tau s_i(H)}{1+a\tau}\right)\\
 &\qquad=\sum_{i=1}^m\bigl(\log(1+\tau(a+s_i(H)))-\log(1+\tau a)\bigr).
\end{aligned}
\end{equation}
Substituting \eqref{eq:shiftlog} into the integral and applying \eqref{eq:powerrep} gives
\begin{align*}
 \KF{M^rK-KM^r}{m}
 &\leqslant c_r\sum_{i=1}^m\int_0^\infty
   \bigl(\log(1+\tau(a+s_i(H)))-\log(1+\tau a)\bigr)
                  \frac{\dd\tau}{\tau^{1+r}}\\*
 &=\sum_{i=1}^m\bigl((a+s_i(H))^r-a^r\bigr)\\*
 &=\KF{(aI+\abs{H})^r-a^rI}{m}.
\end{align*}
The last equality follows from \eqref{eq:fcapprox} applied to $x\mapsto(a+x)^r-a^r$.
\end{proof}

Both \eqref{eq:log} and \eqref{eq:selfadj} are special cases of \eqref{eq:transfer} below, corresponding respectively to $f(x)=\log(1+\tau x)$ with $a=0$ and $f(x)=x^r$ with $a\geqslant0$. The following lemma extends both inequalities to bounded operators.

\begin{lemma}\label{lem:infinite}
Let $a\geqslant0$ and let $f\colon[a,\infty)\to\mathbb R$ be continuous and nondecreasing. Suppose that for every integer $n\geqslant1$, every $1\leqslant m\leqslant n$ and all $M,K\in\mathbb C^{n\times n}$ satisfying $M\geqslant aI$, $K^*=-K$ and $\norm K\leqslant1$,
\begin{equation}\label{eq:transfer}
 \KF{f(M)K-Kf(M)}{m}
 \leqslant\sum_{i=1}^m\bigl(f(a+s_i(MK-KM))-f(a)\bigr).
\end{equation}
Then \eqref{eq:transfer} holds for every $m\geqslant1$ and all $M,K\in\BH$ satisfying $M\geqslant aI$, $K^*=-K$ and $\norm K\leqslant1$.
\end{lemma}
\begin{proof}
If $\dim\HH=d<\infty$, the assertion follows from the hypothesis upon replacing $m$ by $\min\{m,d\}$. We may therefore assume that $\HH$ is infinite-dimensional. Fix $m\geqslant1$.

Suppose first that $M$ has finite spectrum. By the spectral theorem and the separability of $\HH$, there exists an orthonormal basis $\{e_j\}_{j=1}^\infty$ of $\HH$ consisting of eigenvectors of $M$. For each $n\geqslant1$, let $P_n$ denote the orthogonal projection onto $\spn\{e_1,\ldots,e_n\}$. Then
\[
 P_nM=MP_n,\qquad P_nf(M)=f(M)P_n,
\]
and $P_n\to I$ strongly as $n\to\infty$.

For $n\geqslant m$, put
\[
 M_n\dod M|_{P_n\HH},\qquad K_n\dod (P_nKP_n)|_{P_n\HH}.
\]
These operators satisfy
\[
 M_n\geqslant aI_{P_n\HH},\qquad K_n^*=-K_n,\qquad
 \norm{K_n}\leqslant\norm K\leqslant1.
\]
Since $P_n\HH$ reduces $M$, we have $f(M_n)=f(M)|_{P_n\HH}$. Consequently,
\begin{align*}
 M_nK_n-K_nM_n&=\left.P_n(MK-KM)P_n\right|_{P_n\HH},\\
 f(M_n)K_n-K_nf(M_n)&=\left.P_n(f(M)K-Kf(M))P_n\right|_{P_n\HH}.
\end{align*}
Extending both commutators by zero on $(P_n\HH)^\perp$ leaves their first $m$ singular values unchanged. Applying \eqref{eq:transfer} to $M_n$ and $K_n$, we obtain
\begin{align*}
 \KF{P_n(f(M)K-Kf(M))P_n}{m}
 &\leqslant\sum_{i=1}^m\bigl(f(a+s_i(P_n(MK-KM)P_n))-f(a)\bigr)\\
 &\leqslant\sum_{i=1}^m\bigl(f(a+s_i(MK-KM))-f(a)\bigr),
\end{align*}
where the second inequality follows from \eqref{eq:basicproperties} and the monotonicity of $f$.

Since $P_n\to I$ strongly and $\norm{P_n}=1$, we have $P_nWP_n\to W$ strongly for every $W\in\BH$. Hence, by the lower semicontinuity of the Ky Fan $m$-norm in the weak operator topology, cf.~\eqref{eq:lsc}, we obtain
\begin{align*}
 \KF{f(M)K-Kf(M)}{m}
 &\leqslant\liminf_{n\to\infty}\KF{P_n(f(M)K-Kf(M))P_n}{m}\\
 &\leqslant\sum_{i=1}^m\bigl(f(a+s_i(MK-KM))-f(a)\bigr).
\end{align*}
This proves \eqref{eq:transfer} for $M$ with finite spectrum.

For an arbitrary $M\geqslant aI$, we approximate $M$ in the operator norm by operators with finite spectrum. For each $n\geqslant1$, let $\{\Delta_{\ell,n}\}_{\ell=1}^{d_n}$ be a partition of $[a,\norm M]$ into intervals of diameter at most $1/n$. Choose $x_{\ell,n}\in\Delta_{\ell,n}$ and put
\[
 M^{(n)}\dod\sum_{\ell=1}^{d_n} x_{\ell,n}E_M(\Delta_{\ell,n}),
\]
where $E_M$ denotes the spectral measure of $M$. Then $M^{(n)}\geqslant aI$ and $M^{(n)}$ has finite spectrum. By the spectral theorem,
\[
 f(M^{(n)})=\sum_{\ell=1}^{d_n}f(x_{\ell,n})E_M(\Delta_{\ell,n}),
\]
whence
\begin{align*}
 \nnoj{M^{(n)}-M}&\leqslant\frac1n,\\
 \nnoj{f(M^{(n)})-f(M)}&\leqslant
 \sup_{\substack{x,y\in[a,\norm M]\\ |x-y|\leqslant1/n}}|f(x)-f(y)|\longrightarrow0
\end{align*}
by the uniform continuity of $f$ on $[a,\norm M]$. Consequently, both $M^{(n)}K-KM^{(n)}$ and $f(M^{(n)})K-Kf(M^{(n)})$ converge in the operator norm to $MK-KM$ and $f(M)K-Kf(M)$, respectively. Applying the finite-spectrum case of \eqref{eq:transfer} to $M^{(n)}$ and $K$, we obtain
\begin{align*}
 &\KF{f(M)K-Kf(M)}{m}\\*
 &\quad=\lim_{n\to\infty}\KF{f(M^{(n)})K-Kf(M^{(n)})}{m}\\*
 &\quad\leqslant\lim_{n\to\infty}\sum_{i=1}^m
 \bigl(f(a+s_i(M^{(n)}K-KM^{(n)}))-f(a)\bigr)\\*
 &\quad=\sum_{i=1}^m\bigl(f(a+s_i(MK-KM))-f(a)\bigr).
\end{align*}
The last equality follows from the continuity of the approximation numbers with respect to the operator norm, as given by \eqref{eq:lipschitz}, and the continuity of $f$. This completes the proof.
\end{proof}

In particular, \eqref{eq:log} and \eqref{eq:selfadj} hold for bounded operators under the corresponding hypotheses.

\begin{proof}[Proof of Theorem~\ref{thm:main}]
To apply \eqref{eq:selfadj}, we represent $AX-XB$ as an off-diagonal block of a commutator of a positive operator and a skew-adjoint operator. On $\HH\oplus\HH$, put
\[
 M \dod \begin{bmatrix} A&0\\0&B\end{bmatrix},\qquad
 K \dod \begin{bmatrix}0&X\\-X^*&0\end{bmatrix}.
\]
Then $M\geqslant aI$, $K^*=-K$ and
\[
 K^*K=\begin{bmatrix}XX^*&0\\0&X^*X\end{bmatrix},\qquad \norm K=\norm X.
\]
By the continuous functional calculus,
\[
 M^r=\begin{bmatrix} A^r&0\\0&B^r\end{bmatrix}.
\]
Thus, setting $Z\dod AX-XB$ and $Y\dod A^rX-XB^r$, we obtain
\[
 MK-KM=\begin{bmatrix}0&Z\\Z^*&0\end{bmatrix},\qquad
 M^rK-KM^r=\begin{bmatrix}0&Y\\Y^*&0\end{bmatrix}.
\]
Since $MK-KM$ is self-adjoint,
\[
 \abs{MK-KM}
 =\abs{\begin{bmatrix}0&Z\\Z^*&0\end{bmatrix}}
 =\begin{bmatrix}ZZ^*&0\\0&Z^*Z\end{bmatrix}^{1/2}
 =\begin{bmatrix}\abs{Z^*}&0\\0&\abs{Z}\end{bmatrix}.
\]

We show that the sequence of approximation numbers of $MK-KM$ is obtained by repeating each term of the sequence for $Z$ twice. Let $Z=U\abs Z$ be the polar decomposition of $Z$ \cite[Ch.~1]{Simon}. Since $\abs{Z^*}=U\abs ZU^*$ and $U$ maps $\overline{\operatorname{ran}\abs Z}$ unitarily onto $\overline{\operatorname{ran}\abs{Z^*}}$, the spectral theorem gives
\[
 E_{\abs{Z^*}}((c,\infty))=U E_{\abs Z}((c,\infty))U^*,\qquad c\geqslant0.
\]
The corresponding spectral subspaces therefore have the same dimension. It follows that
\begin{align*}
 &\dim E_{\abs{MK-KM}}((c,\infty))(\HH\oplus\HH)\\*
 &\quad=\dim E_{\abs{Z^*}}((c,\infty))\HH+\dim E_{\abs Z}((c,\infty))\HH\\*
 &\quad=2\dim E_{\abs Z}((c,\infty))\HH.
\end{align*}
Since the dimension on the left is either even or infinite, it is less than $2j-1$ if and only if it is less than $2j$. Applying \eqref{eq:spectralcount} and repeating the argument for $Y$, we obtain, for every $j\geqslant1$,
\begin{align*}
 s_{2j-1}(MK-KM)&=s_{2j}(MK-KM)=s_j(Z),\\
 s_{2j-1}(M^rK-KM^r)&=s_{2j}(M^rK-KM^r)=s_j(Y).
\end{align*}

Since $K/\norm X$ is a skew-adjoint contraction, we may apply \eqref{eq:selfadj}, as extended by Lemma~\ref{lem:infinite} with $f(x)=x^r$, to $M$ and $K/\norm X$. For every $m\geqslant1$ this gives
\begin{align*}
 \frac{2}{\norm X}\sum_{j=1}^m s_j(Y)
 &=\frac{1}{\norm X}\sum_{i=1}^{2m}s_i(M^rK-KM^r)\\*
 &\leqslant\sum_{i=1}^{2m}\left(\left(a+\frac{s_i(MK-KM)}{\norm X}\right)^r-a^r\right)\\*
 &=2\sum_{j=1}^m\left(\left(a+\frac{s_j(Z)}{\norm X}\right)^r-a^r\right).
\end{align*}
Multiplying by $\norm X/2$ and applying \eqref{eq:fcapprox} to $x\mapsto(a+x)^r-a^r$, we obtain
\begin{align*}
 \KF{A^rX-XB^r}{m}
 &\leqslant \norm X\sum_{j=1}^m\left(\left(a+\frac{s_j(Z)}{\norm X}\right)^r-a^r\right)\\*
 &=\norm X\,\KF{\left(aI+\frac{\abs{AX-XB}}{\norm X}\right)^r-a^rI}{m}.
\end{align*}
Since $m\geqslant1$ is arbitrary, this proves \eqref{eq:main}.

If the right-hand side of \eqref{eq:main} belongs to $\CP$, the Ky Fan dominance principle implies that $A^rX-XB^r\in\CP$ and yields \eqref{eq:mainnorm}. Taking $a\dod 0$ in \eqref{eq:main} and \eqref{eq:mainnorm} gives \eqref{eq:unshift} and \eqref{eq:target}, respectively.

To prove optimality, let $P$ be a rank-one orthogonal projection on $\HH$ and let $b>0$. Put
\[
 A\dod aI+bP,\qquad B\dod aI,\qquad X\dod P.
\]
Since $\norm X=1$ and $AX-XB=bP$, we have
\[
 \abs{A^rX-XB^r}=\bigl((a+b)^r-a^r\bigr)P
 =(aI+\abs{AX-XB})^r-a^rI.
\]
Thus equality holds in both \eqref{eq:main} and \eqref{eq:mainnorm} for every $a\geqslant0$ and $0<r<1$. Moreover, for each fixed $a>0$,
\begin{align*}
 \frac{\norm{A^rX-XB^r}_\Phi}
 {\norm X^{1-r}\norm{\abs{AX-XB}^r}_\Phi}
 &=\frac{(a+b)^r-a^r}{b^r}\\*
 &=\left(1+\frac ab\right)^r-\left(\frac ab\right)^r
 \longrightarrow1\qquad(b\to\infty).
\end{align*}
Hence the constant in \eqref{eq:target} is optimal even under the additional assumption $A,B\geqslant aI$ for a prescribed $a>0$.
\end{proof}

\section{Reverse weak majorization for powers greater than one}\label{sec:consequences}

Applying Theorem~\ref{thm:main} with exponent $1/p$ and using the convexity of $t\mapsto(a+t)^p-a^p$, we obtain the following reverse weak majorization.

\begin{theorem}\label{thm:powers}
Let $a\geqslant0$, $p>1$ and $A,B,X\in\BH$. If $A,B\geqslant aI$ and $X\ne0$, then
\begin{equation}\label{eq:powermajor}
 \norm{X}\negt\left(\negp\left(aI+\frac{\abs{AX-XB}}{\norm{X}}\right)^{\negt p}-a^pI\right)
 \prec_w\abs{A^pX-XB^p}.
\end{equation}
In particular, $\abs{AX-XB}^p\prec_w \norm{X}^{p-1}\abs{A^pX-XB^p}$.
The constant $1$ is optimal for each $p>1$ and each fixed $a\geqslant0$.
\end{theorem}
\begin{proof}
Since $A,B\geqslant aI$, the spectral theorem gives $A^p,B^p\geqslant a^pI$. Applying Theorem~\ref{thm:main} to $A^p,B^p,X$ with exponent $1/p$ and lower bound $a^p$, and dividing by $\norm{X}$, we obtain
\[
 \frac{\abs{AX-XB}}{\norm{X}}\prec_w
 \left(a^pI+\frac{\abs{A^pX-XB^p}}{\norm{X}}\right)^{\negt1/p}-aI.
\]
Let $S$ and $T$ denote the operators on the left and right, respectively. Since $g(t)\eqd(a+t)^p-a^p$ is increasing and convex on $[0,\infty)$ and $g(0)=0$, \eqref{eq:fcapprox} and \cite[Proposition~1.2]{Hiai} give, for every $m\geqslant1$,
\[
 \KF{g(S)}{m}
 =\sum_{j=1}^m g(s_j(S))
 \leqslant\sum_{j=1}^m g(s_j(T))
 =\KF{g(T)}{m}.
\]
Hence
\begin{align*}
 g\left(\frac{\abs{AX-XB}}{\norm{X}}\right)
 &\prec_w g\left(\negp\left(a^pI+\frac{\abs{A^pX-XB^p}}{\norm{X}}\right)^{\negt1/p}-aI\right)\\
 &=\frac{\abs{A^pX-XB^p}}{\norm{X}}.
\end{align*}
Multiplication by $\norm{X}$ proves \eqref{eq:powermajor}. The unshifted inequality follows by taking $a\dod 0$.
For the operators $A,B,X$ used in the proof of optimality in Theorem~\ref{thm:main}, both sides of \eqref{eq:powermajor} are equal to $((a+b)^p-a^p)P$. The optimality of the constant $1$ in the unshifted inequality follows from the fact that, for every fixed $a\geqslant0$, $\lim_{b\to\infty}b^p/((a+b)^p-a^p)=1$.
\end{proof}

For $\norm X\leqslant1$, the unshifted inequality in Theorem~\ref{thm:powers} improves the factor $(5/4)^p$ in the norm inequality of Bhatia and Kittaneh \cite[Theorem~8, (25)]{BK} to $1$.

For positive operators, Theorem~\ref{thm:powers} also improves the constant in a norm inequality of Joci\'c. Let $p>1$ and $A,B,X\in\BH$ be such that $A,B\geqslant0$ and $A^pX-XB^p\in\CP$. For $p\geqslant3$, applying \cite[Theorem~3.1]{J97} to $A$ and $-B$, we obtain
\[
 \norm{\abs{AX-XB}^p}_\Phi
 \leqslant 2^{p-1}\norm X^{p-1}\norm{A^pX-XB^p}_\Phi.
\]
In \cite[p.~33]{J97}, Joci\'c asked whether his Theorem~3.1 could be extended to $1<p<3$. For positive $A$ and $B$, Theorem~\ref{thm:powers} and the Ky Fan dominance principle yield, for every $p>1$,
\[
 \norm{\abs{AX-XB}^p}_\Phi
 \leqslant\norm X^{p-1}\norm{A^pX-XB^p}_\Phi.
\]
Thus, in the positive case, the estimate extends to $1<p<3$, and the factor $2^{p-1}$ for $p\geqslant3$ is improved to the optimal constant $1$. The question for arbitrary self-adjoint operators is not settled by this argument.

The preceding inequality can be expressed in terms of the $p$-modification of $\Phi$. Recall that, for $p\geqslant1$, the $p$-modification $\Phi^{(p)}$ of $\Phi$ is defined on finitely supported sequences $\xi=(\xi_j)$ by
\[
 \Phi^{(p)}(\xi) \eqd \Phi\bigl((|\xi_j|^p)_{j\geqslant1}\bigr)^{1/p}.
\]
Then $\Phi^{(p)}$ is again a symmetric norming function \cite[p.~2064]{J09}. The corresponding symmetrically normed ideal and its norm are given by
\[
 {\mathcalb C}_{\Phi^{(p)}}(\HH) \eqd \{T\in\cci:\abs{T}^p\in\CP\},\qquad
 \norm{T}_{\Phi^{(p)}} \eqd \norm{\abs{T}^p}_\Phi^{1/p}.
\]
\par\pagebreak[3]
\par\noindent In terms of these norms, Theorem~\ref{thm:powers} yields the following estimate for fractional powers of positive operators.
\begin{corollary}\label{cor:modified}
Let $p>1$ and let $\Phi$ be a symmetric norming function. Suppose that $A,B,X\in\BH$, $A,B\geqslant0$ and $AX-XB\in\CP$. Then $A^{1/p}X-XB^{1/p}\in{\mathcalb C}_{\Phi^{(p)}}(\HH)$ and
\begin{equation}\label{eq:modified}
 \norm{A^{1/p}X-XB^{1/p}}_{\Phi^{(p)}}
 \leqslant\norm{X}^{1-1/p}\norm{AX-XB}_\Phi^{1/p}.
\end{equation}
\end{corollary}
\begin{proof}
We may assume $X\ne0$. By Theorem~\ref{thm:powers} applied to $A^{1/p}$ and $B^{1/p}$ with $a\dod0$, and by Ky Fan dominance,
\[
 \norm{A^{1/p}X-XB^{1/p}}_{\Phi^{(p)}}^p
 =\norm{\abs{A^{1/p}X-XB^{1/p}}^p}_\Phi
 \leqslant\norm X^{p-1}\norm{AX-XB}_\Phi.
\]
Taking $p$th roots proves \eqref{eq:modified}.
\end{proof}

In the case of Schatten--von Neumann norms, Theorem~\ref{thm:main} yields, for $A,B,X\in\BH$ with $A,B\geqslant0$, $1\leqslant q<\infty$ and $0<r<1$,
\[
 \norm{A^rX-XB^r}_q\leqslant\norm{X}^{1-r}\biggl(\sum_{j\geqslant1}s_j(AX-XB)^{rq}\biggr)^{\negt1/q}
\]
whenever the sum is finite. The constant $1$ is sharp for every $q$ and $r$ by the rank-one example in the proof of Theorem~\ref{thm:main}.

For $q=1/r$ this reduces to \eqref{eq:modified} with $p=1/r$ and $\Phi$ corresponding to the trace norm, namely
\[
 \norm{A^rX-XB^r}_{1/r}\leqslant\norm{X}^{1-r}\norm{AX-XB}_1^r,
 \qquad 0<r<1.
\]
For $r=1/2$ and $X=I$, squaring both sides gives the Powers--St{\o}rmer inequality stated in the introduction.

The case $q=1/r$ is also of interest in connection with the perturbation estimates of Aleksandrov and Peller. Indeed, by \cite[Theorem~11.2]{AP}, if $f$ is an $r$-H\"older function on $\mathbb R$ and $A,B$ are bounded self-adjoint operators, then $AX-XB\in\mathcalb C_1(\HH)$ implies
\[
 \sup_{j\geqslant1}j^r s_j(f(A)X-Xf(B))<\infty.
\]
For $f(x)=|x|^r$ and positive $A,B$, Corollary~\ref{cor:modified} gives the stronger conclusion
\[
 \sum_{j\geqslant1}s_j(A^rX-XB^r)^{1/r}<\infty,
\]
together with the sharp norm estimate above.

\section{A conjecture for operator-monotone functions}\label{sec:scope}

We now consider whether Theorem~\ref{thm:main} extends to arbitrary continuous nonnegative operator-monotone functions. The following conjecture is motivated by the question of Bhatia and Kittaneh \cite[pp.~258--259]{BK}. For matrices with $a=0$ and $\norm X=1$, Ky Fan dominance identifies the assertion below with the corresponding case of Herrera's conjecture \cite[Conjecture~1.8]{Herrera}. Our formulation allows for a common spectral lower bound and does not require compactness of $A$ or $B$.

\begin{conjecture}\label{conj:monotone}
Let $f\colon[0,\infty)\to[0,\infty)$ be continuous and operator monotone. Let $\HH$ be a separable complex Hilbert space and let $A,B,X\in\BH$ satisfy $A,B\geqslant aI$ for some $a\geqslant0$ and $X\ne0$. Then
\[
 \abs{f(A)X-Xf(B)}
 \prec_w \norm{X}\negt\left(f\negt\left(aI+\frac{\abs{AX-XB}}{\norm{X}}\right)-f(a)I\right).
\]
\end{conjecture}

The following proposition shows that Conjecture~\ref{conj:monotone} is equivalent to a Ky Fan norm inequality for matrices involving the rational function $x\mapsto x/(1+x)$. We state the inequality for $x\mapsto x/(1+tx)$, $t>0$, in order to relate it to Lemma~\ref{lem:integrated}. For a related reduction in the case where $f$ is applied to the norm of the commutator, see Herrera \cite[Lemmas~5.3 and~5.4]{Herrera}.

\begin{proposition}\label{prop:equivalent}
Conjecture~\ref{conj:monotone} is equivalent to the following assertion. Let $n\geqslant1$ and let $M,K\in\mathbb C^{n\times n}$ satisfy $M\geqslant0$, $K^*=-K$ and $\norm K\leqslant1$. Put
\[
 M_t\eqd M(I+tM)^{-1},\qquad H_t\eqd M_tK-KM_t,\qquad t\geqslant0.
\]
Then for every $m\geqslant1$ and $t>0$,
\begin{equation}\label{eq:pointwise}
 \KF{H_t}{m}\leqslant\sum_{i=1}^m\frac{s_i(H_0)}{1+t s_i(H_0)}.
\end{equation}
In particular, Conjecture~\ref{conj:monotone} holds if and only if \eqref{eq:pointwise} holds for $t=1$ and all such $n,M,K,m$.
\end{proposition}
\begin{proof}
Suppose first that Conjecture~\ref{conj:monotone} holds. For $t>0$ the function $f_t(x)\eqd x/(1+tx)$ is operator monotone. Since \eqref{eq:pointwise} holds trivially for $K=0$, we may assume that $K\ne0$. Applying the conjecture to $f_t$ with $A\dod B\dod M$, $a\dod0$ and $X\dod K$ gives \eqref{eq:pointwise} by \eqref{eq:fcapprox}, since
\[
 \norm K f_t(x/\norm K)=\frac{x}{1+tx/\norm K}\leqslant f_t(x)
 \qquad(x\geqslant0,\ 0<\norm K\leqslant1).
\]
Moreover, applying the case $t=1$ of \eqref{eq:pointwise} to $tM$ and $K$ gives
\[
 t\KF{H_t}{m}\leqslant\sum_{i=1}^m\frac{t s_i(H_0)}{1+t s_i(H_0)}.
\]
Dividing by $t$ gives \eqref{eq:pointwise} for every $t>0$.

Conversely, assume that \eqref{eq:pointwise} holds under the hypotheses of the proposition. Replacing $A,B$ by $A-aI,B-aI$ and $f$ by $x\mapsto f(a+x)-f(a)$ leaves both sides of the conjectured inequality unchanged. The new function is again nonnegative and operator monotone, so we may assume $a=0$ and $f(0)=0$.

By Lemma~\ref{lem:infinite} and the block matrix argument in the proof of Theorem~\ref{thm:main}, it suffices to prove \eqref{eq:transfer} for matrices with $a=0$. Let $\nu$ be the finite positive measure on $[0,\infty]$ in the L\"owner representation \cite[Proposition~1.1]{Chansangiam}. Since $\nu(\{0\})=f(0)=0$, we have
\[
 f(x)=bx+\int_{(0,\infty)}\frac{x(1+\lambda)}{x+\lambda}\dd\mu(\lambda),
\]
where $b\dod\nu(\{\infty\})$ and $\mu$ is the restriction of $\nu$ to $(0,\infty)$. The integral converges in operator norm for bounded positive operators, since
\[
 0\leqslant\frac{x(1+\lambda)}{x+\lambda}\leqslant\max\{1,R\},
 \qquad 0\leqslant x\leqslant R,\quad\lambda>0.
\]
Using the identity $x(1+\lambda)/(x+\lambda)=(1+1/\lambda)\,x/(1+x/\lambda)=(1+1/\lambda)f_{1/\lambda}(x)$, the triangle inequality and \eqref{eq:pointwise}, we obtain
\begin{align*}
 \KF{f(M)K-Kf(M)}{m}
 &\leqslant b\KF{H_0}{m}
 +\int_{(0,\infty)}(1+1/\lambda)\KF{H_{1/\lambda}}{m}\dd\mu(\lambda)\\
 &\leqslant\sum_{i=1}^m\left(b s_i(H_0)+\int_{(0,\infty)}
 \frac{(1+\lambda)s_i(H_0)}{\lambda+s_i(H_0)}\dd\mu(\lambda)\right)\\
 &=\sum_{i=1}^m f(s_i(H_0)).
\end{align*}
This is \eqref{eq:transfer} for $a=0$.
\end{proof}

Integrating \eqref{eq:pointwise} over $[0,\tau]$, we would obtain
\[
 \int_0^\tau\KF{H_t}{m}\dd t
 \leqslant\sum_{i=1}^m\log(1+\tau s_i(H_0)),
\]
which is precisely the inequality established in Lemma~\ref{lem:integrated}. This integral estimate suffices for the logarithmic inequality, since
\[
 \log(1+\tau x)=\int_0^\tau\frac{x}{1+tx}\dd t.
\]
For an arbitrary operator-monotone function, however, the measure in the L\"owner representation may be concentrated at a single point. The validity of the integral estimate for every $\tau>0$ does not, in general, imply the corresponding pointwise inequality.

The argument of Lemma~\ref{lem:integrated}, with a different choice of weights, yields the following partial result. For $m=1$ the conclusion also follows from the operator-norm estimate of Colbrook \cite[Theorem~1.5]{Colbrook} applied to $f_t(x)=x/(1+tx)$.

\begin{proposition}\label{prop:small}
Let $M,K$ and $H_t$ be as in Proposition~\ref{prop:equivalent}. Then \eqref{eq:pointwise} holds for every $m\geqslant1$ whenever $t>0$ and $t\norm{H_0}\leqslant1$. For $m=1$ it holds for every $t>0$.
\end{proposition}
\begin{proof}
Fix $\tau>0$. As in the proof of Lemma~\ref{lem:integrated}, we may assume $m\leqslant n$ and write $h_i(t)\eqd s_i(H_t)$. For $0\leqslant t\leqslant\tau$, put
\begin{align*}
 F(t,\tau)&\eqd\sum_{i=1}^m\log(1+(\tau-t)h_i(t)),\\
 G(t)&\eqd\sum_{i=1}^m\frac{h_i(t)}{1+(\tau-t)h_i(t)}.
\end{align*}
Thus $G(t)=\partial F(t,\tau)/\partial\tau$ for $0\leqslant t<\tau$, and
\[
 G(0)=\sum_{i=1}^m\frac{s_i(H_0)}{1+\tau s_i(H_0)},\qquad
 G(\tau)=\KF{H_\tau}{m}.
\]
It therefore suffices to prove that $G(\tau)\leqslant G(0)$.

To compare these two values, we now differentiate with respect to $t$. The functions $h_i$ are Lipschitz on $[0,\tau]$, and so is $G$, since the denominators are bounded below by one. Hence $G(\tau)-G(0)=\int_0^\tau G'(t)\dd t$, and it suffices to show that $G'(t)\leqslant0$ almost everywhere. With the notation of Lemma~\ref{lem:integrated} and its proof, formula \eqref{eq:derivative} gives, for almost every $t\in(0,\tau)$,
\begin{align*}
 G'(t)
 &=\sum_{i=1}^m\frac{h_i'(t)+h_i(t)^2}{(1+(\tau-t)h_i(t))^2}\\
 &=\sum_{i=1}^m\psi_t(h_i(t))\bigl(h_i(t)-2\mu_i(t)\bigr),
 \qquad \psi_t(x)\eqd\frac{x}{(1+(\tau-t)x)^2}.
\end{align*}
For $m=1$, Lemma~\ref{lem:orbital} gives $G'(t)\leqslant0$ almost everywhere, since $\psi_t(h_1(t))\geqslant0$.

Suppose now that $m>1$ and $\tau\norm{H_0}\leqslant1$. Since
\[
 (I+tM)H_t(I+tM)=MK(I+tM)-(I+tM)KM=H_0,
\]
we have
\[
 H_t=(I+tM)^{-1}H_0(I+tM)^{-1}.
\]
As $\norm{(I+tM)^{-1}}\leqslant1$, it follows that
\[
 (\tau-t)h_1(t)=(\tau-t)\norm{H_t}
 \leqslant\tau\norm{H_0}\leqslant1.
\]
Consequently,
\[
 \psi_t'(x)=\frac{1-(\tau-t)x}{(1+(\tau-t)x)^3}
 \geqslant0,\qquad 0\leqslant x\leqslant h_1(t).
\]
It follows that
\[
 \psi_t(h_1(t))\geqslant\cdots\geqslant\psi_t(h_m(t))\geqslant0.
\]
Hence Lemma~\ref{lem:orbital} again yields $G'(t)\leqslant0$ almost everywhere.

In either case, integration gives $G(\tau)\leqslant G(0)$, which proves \eqref{eq:pointwise} at $t=\tau$.
\end{proof}

\par\pagebreak[3]
The condition $\tau\norm{H_0}\leqslant1$ in Proposition~\ref{prop:small} ensures that the weights in the proof are nonincreasing. To see how this ordering can fail even when equality holds in \eqref{eq:pointwise}, it suffices to construct a commutator with two distinct singular values greater than $1/\tau$. For $x>0$ put
\[
 D_x\eqd\begin{bmatrix}x&0\\0&0\end{bmatrix},\qquad
 J\dod\begin{bmatrix}0&1\\-1&0\end{bmatrix}.
\]
The identity $D_x(I+tD_x)^{-1}=D_{x/(1+tx)}$ gives
\[
 D_x(I+tD_x)^{-1}J-JD_x(I+tD_x)^{-1}
 =\frac{x}{1+tx}\begin{bmatrix}0&1\\1&0\end{bmatrix}.
\]
Both singular values are equal to $x/(1+tx)$. To obtain two distinct values, take $u>v>1/\tau$ and set
\[
 M\dod D_u\oplus D_v,\qquad K\dod J\oplus J.
\]
Then $K^*=-K$, $\norm K=1$ and
\[
 h_1(t)=h_2(t)=\frac{u}{1+tu},\qquad
 h_3(t)=h_4(t)=\frac{v}{1+tv}.
\]
Consequently \eqref{eq:pointwise} holds with equality for every $t\geqslant0$ and every $m$. Since
\[
 \psi_0(h_2(0))=\psi_0(u)<\psi_0(v)=\psi_0(h_3(0)),
\]
continuity implies that
\[
 \psi_t(h_2(t))<\psi_t(h_3(t))
\]
for all sufficiently small $t>0$.

For either $x=u$ or $x=v$ we have
\[
 \frac{x/(1+tx)}{1+(\tau-t)x/(1+tx)}=\frac{x}{1+\tau x}.
\]
Thus $G(t)=G(0)$ throughout $[0,\tau]$, although for all sufficiently small $t>0$ the coefficients in the expression for $G'(t)$ do not satisfy the hypotheses of Lemma~\ref{lem:orbital}. Hence the argument used for logarithms does not suffice to establish \eqref{eq:pointwise} in full generality.

In view of Propositions~\ref{prop:equivalent} and~\ref{prop:small}, to prove Conjecture~\ref{conj:monotone} it suffices to establish \eqref{eq:pointwise} for $t=1$, $m\geqslant2$ and $\norm{MK-KM}>1$.

\textbf{Funding:}
The research of the authors was partially funded by Faculty of Mathematics University of Belgrade through the grant by the Ministry of Science, Technological Development and Innovation of the Republic of Serbia (the contract no 451-03-136/2025-03/200104)

\medskip

\textbf{Data availability statement:} No datasets were generated or analyzed during the current study.

\medskip

\textbf{Declarations:} The authors declare no competing interests.


\smallskip


\begin{thebibliography}{99}
\setlength{\baselineskip}{10.3pt}
\bibitem{AP} A.~B.~Aleksandrov, V.~V.~Peller, Functions of operators under perturbations of class $S_p$, \emph{J. Funct. Anal.} \textbf{258} (2010), 3675--3724. \href{https://doi.org/10.1016/j.jfa.2010.02.011}{doi:10.1016/j.jfa.2010.02.011}.
\bibitem{Ando} T.~Ando, Comparison of norms $|||f(A)-f(B)|||$ and $|||f(|A-B|)|||$, \emph{Math. Z.} \textbf{197} (1988), 403--409. \href{https://doi.org/10.1007/BF01418338}{doi:10.1007/BF01418338}.
\bibitem{Bhatia} R.~Bhatia, \emph{Matrix Analysis}, Graduate Texts in Mathematics, vol.~169, Springer, New York, 1997. \href{https://doi.org/10.1007/978-1-4612-0653-8}{doi:10.1007/978-1-4612-0653-8}.
\bibitem{BK} R.~Bhatia, F.~Kittaneh, Some inequalities for norms of commutators, \emph{SIAM J. Matrix Anal. Appl.} \textbf{18} (1997), 258--263. \href{https://doi.org/10.1137/S0895479895293235}{doi:10.1137/S0895479895293235}.
\bibitem{BMS} A.~Bikchentaev, E.~McDonald, F.~Sukochev, Ando's inequality for uniform submajorization, \emph{Linear Algebra Appl.} \textbf{605} (2020), 206--226. \href{https://doi.org/10.1016/j.laa.2020.07.015}{doi:10.1016/j.laa.2020.07.015}.
\bibitem{BKS} M.~Sh.~Birman, L.~S.~Koplienko, M.~Z.~Solomyak, \href{https://www.mathnet.ru/eng/ivm6330}{Estimates of the spectrum of a difference of fractional powers of selfadjoint operators}, \emph{Izv. Vyssh. Uchebn. Zaved. Mat.} (1975), no.~3, 3--10.
\bibitem{Boy} K.~N.~Boyadzhiev, Some inequalities for generalized commutators, \emph{Publ. Res. Inst. Math. Sci.} \textbf{26} (1990), 521--527. \href{https://doi.org/10.2977/PRIMS/1195170960}{doi:10.2977/PRIMS/1195170960}.
\bibitem{Chansangiam} P.~Chansangiam, Integral representations and decompositions of operator monotone functions on the nonnegative reals, preprint (2013), \href{https://arxiv.org/abs/1304.7936}{arXiv:1304.7936}.
\bibitem{Colbrook} M.~J.~Colbrook, Sharp fractional-power intertwining inequalities, research manuscript dated 3 November 2026, AIM Problem 897. \href{https://github.com/MColbrook/AIM/blob/b2ec0fac559f532fc0ed04fce81deea0ce07c68b/research/solutions/897-fractional-power-intertwining/aim897.pdf}{Manuscript (GitHub, revision b2ec0fa)}.
\bibitem{Fan} K.~Fan, Maximum properties and inequalities for the eigenvalues of completely continuous operators, \emph{Proc. Natl. Acad. Sci. USA} \textbf{37} (1951), 760--766. \href{https://doi.org/10.1073/pnas.37.11.760}{doi:10.1073/pnas.37.11.760}.
\bibitem{GK} I.~C.~Gohberg, M.~G.~Kre\u{\i}n, \emph{Introduction to the Theory of Linear Nonselfadjoint Operators in Hilbert Space}, Translations of Mathematical Monographs, vol.~18, American Mathematical Society, Providence, RI, 1969. \href{https://doi.org/10.1090/mmono/018}{doi:10.1090/mmono/018}.
\bibitem{Herrera} D.~Herrera, On the commutator modulus of continuity for operator monotone functions, preprint (2023), \href{https://arxiv.org/abs/2311.17448}{arXiv:2311.17448}.
\bibitem{Hiai} F.~Hiai, Log-majorizations and norm inequalities for exponential operators, \emph{Banach Center Publ.} \textbf{38} (1997), 119--181. \href{https://doi.org/10.4064/-38-1-119-181}{doi:10.4064/-38-1-119-181}.
\bibitem{J97} D.~R.~Joci\'c, Norm inequalities for self-adjoint derivations, \emph{J. Funct. Anal.} \textbf{145} (1997), 24--34. \href{https://doi.org/10.1006/jfan.1996.3004}{doi:10.1006/jfan.1996.3004}.
\bibitem{J99} D.~R.~Joci\'c, Integral representation formula for generalized normal derivations, \emph{Proc. Amer. Math. Soc.} \textbf{127} (1999), 2303--2314. \href{https://doi.org/10.1090/S0002-9939-99-04802-9}{doi:10.1090/S0002-9939-99-04802-9}.
\bibitem{J09} D.~R.~Joci\'c, Multipliers of elementary operators and comparison of row and column space Schatten $p$ norms, \emph{Linear Algebra Appl.} \textbf{431} (2009), 2062--2070. \href{https://doi.org/10.1016/j.laa.2009.06.042}{doi:10.1016/j.laa.2009.06.042}.
\bibitem{JLM} D.~R.~Joci\'c, M.~Lazarevi\'c, S.~Milo\v{s}evi\'c, Inequalities for generalized derivations of operator monotone functions in norm ideals of compact operators, \emph{Linear Algebra Appl.} \textbf{586} (2020), 43--63. \href{https://doi.org/10.1016/j.laa.2019.10.009}{doi:10.1016/j.laa.2019.10.009}.
\bibitem{KK} F.~Kittaneh, H.~Kosaki, Inequalities for the Schatten $p$-norm V, \emph{Publ. Res. Inst. Math. Sci.} \textbf{23} (1987), 433--443. \href{https://doi.org/10.2977/prims/1195176547}{doi:10.2977/prims/1195176547}.
\bibitem{LV} T.~A.~Loring, F.~Vides, Estimating norms of commutators, \emph{Exp. Math.} \textbf{24} (2015), 106--122. \href{https://doi.org/10.1080/10586458.2014.958355}{doi:10.1080/10586458.2014.958355}; \href{https://arxiv.org/abs/1301.4252}{arXiv:1301.4252}.
\bibitem{Ped} G.~K.~Pedersen, A commutator inequality, in \emph{Operator Algebras, Mathematical Physics, and Low-Dimensional Topology} (Istanbul, 1991), Research Notes in Mathematics, vol.~5, A K Peters, Wellesley, MA, 1993, 233--235.
\bibitem{PS} R.~T.~Powers, E.~St{\o}rmer, Free states of the canonical anticommutation relations, \emph{Comm. Math. Phys.} \textbf{16} (1970), 1--33. \href{https://doi.org/10.1007/BF01645492}{doi:10.1007/BF01645492}.
\bibitem{ReedSimon} M.~Reed, B.~Simon, \emph{Methods of Modern Mathematical Physics, I: Functional Analysis}, revised and enlarged ed., Academic Press, New York, 1980.
\bibitem{Simon} B.~Simon, \emph{Trace Ideals and Their Applications}, 2nd ed., Mathematical Surveys and Monographs, vol.~120, American Mathematical Society, Providence, RI, 2005. \href{https://doi.org/10.1090/surv/120}{doi:10.1090/surv/120}.
\end{thebibliography}
\end{document}